\documentclass[11pt]{amsart}
\usepackage[T1]{fontenc}
\usepackage{lmodern,amssymb}
\usepackage{microtype}
\usepackage[hidelinks]{hyperref}
\hypersetup{
  pdftitle={Burnside identities in involutory quandles and group cores},
  pdfauthor={Amir Saki and Usef Faghihi}
}
\newtheorem{theorem}{Theorem}
\newtheorem{proposition}{Proposition}
\newtheorem{lemma}{Lemma}
\DeclareMathOperator{\Core}{Core}
\DeclareMathOperator{\Dis}{Dis}
\title[Burnside identities in involutory quandles]{Burnside identities in involutory quandles and group cores}
\author{Amir Saki}
\address{Universit\'e du Qu\'ebec \`a Trois-Rivi\`eres, Trois-Rivi\`eres, Qu\'ebec, Canada}
\email{amir.saki.math@gmail.com}
\author{Usef Faghihi}
\address{Universit\'e du Qu\'ebec \`a Trois-Rivi\`eres, Trois-Rivi\`eres, Qu\'ebec, Canada}
\email{usef.faghihi@uqtr.ca}
\date{}
\begin{document}
\begin{abstract}
Bergman asked whether the \(n\)-th Burnside identity for involutory quandles implies every quandle identity shared by the cores of groups satisfying \(g^n=1\). We prove that the answer is affirmative for \(n=1,2\) and negative for every \(n\geq3\). For each \(n\geq3\), we construct a finite involutory quandle in which every trajectory returns to its initial element at step \(n\). Its displacement group contains an element whose order does not divide \(n\). The proof uses graded associative algebras for odd \(n\) and upper triangular matrices for even \(n\).
\end{abstract}
\maketitle
\enlargethispage{\baselineskip}

\section{Introduction}

Let \(G\) be a group. For each \(x,y\in G\), define \(x*y=yx^{-1}y\). The resulting involutory quandle is called the \emph{core} of \(G\) and is denoted by \(\Core(G)\). Given two elements \(x_0,x_1\) of an involutory quandle, define \(x_{i+1}=x_{i-1}*x_i\) for each \(i\geq1\). The resulting sequence is called a trajectory. In \(\Core(G)\), we have \(x_i=x_0(x_0^{-1}x_1)^i\). For each positive integer \(n\), let \(B_n\) denote the identity \(x_n=x_0\) for every starting pair. Thus \(\Core(G)\) satisfies \(B_n\) if and only if \(g^n=1\) for each \(g\in G\) \cite[Lemma~7.6]{Bergman}.

Bergman asked whether \(B_n\) implies every quandle identity that holds in the cores of groups satisfying \(g^n=1\) \cite[Question~7.7]{Bergman}. Each trajectory in \(B_n\) is determined by its two initial elements. A composition of right translations can depend on more than two elements. For each \(n\geq3\), we use the order of such a composition to show that \(B_n\) does not imply all these identities.

Burnside keis also arise in knot theory. Niebrzydowski and Przytycki impose Burnside relations on the involutory quandle of a link and use the resulting quotients to study \(n\)-moves, local operations that insert or remove \(n\) half-twists \cite[Section~1]{NP}. Let \(Q\) be a kei satisfying \(B_n\). A colouring by \(Q\) is a homomorphism from this quotient to \(Q\). Our result gives finite keis that can be used for such colourings and that fail identities shared by all cores of groups satisfying \(g^n=1\). Whether these targets distinguish any links that the group-core targets cannot distinguish remains a question for further work.

\begin{theorem}\label{thm:main}
Bergman's Question~7.7 has an affirmative answer for \(n=1,2\) and a negative answer for every \(n\geq3\). For each \(n\geq3\), there is a finite kei giving a counterexample.
\end{theorem}

In differential geometry, point symmetries of a symmetric space satisfy the involutory quandle identities \cite[Chapter~I]{Loos}. This provides a geometric setting for the distinction between periodic trajectories and orders of compositions of symmetries.

\section{The displacement test}

A \emph{kei}, or involutory quandle, is a nonempty set \(Q\) with a binary operation \( * \) satisfying the following identities for all \(x,y,z\in Q\) \cite[Section~1]{NP}.
\[
x*x=x,\qquad (x*y)*y=x,\qquad
(x*y)*z=(x*z)*(y*z).
\]
For each \(y\in Q\), let \(R_y\) denote the right translation defined by \(R_y(x)=x*y\). The identities imply that \(R_y\) fixes \(y\), satisfies \(R_y^2=\mathrm{id}\), and preserves the operation. The displacement group \(\Dis(Q)\) is generated by the products \(R_xR_y\) for \(x,y\in Q\). This is the usual definition in the involutory case \cite[Section~2]{BS}. Composition acts from right to left.

Let \(G\) be a group. In \(\Core(G)\), we have \(R_yR_x(z)=yx^{-1}zx^{-1}y\). Hence any even word \(T\) in right translations has the form \(T(z)=uzv\) for fixed \(u,v\in G\). Assume that \(g^n=1\) for each \(g\in G\). Then \(T^n(z)=u^nzv^n=z\) for every \(z\). For a word of fixed even length, this is a quandle identity with one variable for each right translation and one for the input. To disprove the implication in Question~7.7, it suffices to find a kei satisfying \(B_n\) with an element \(T\in\Dis(Q)\) for which \(T^n\ne\mathrm{id}\).

In both constructions we use a conjugation-invariant set \(Q\) of involutions in a finite group. Since \(x=x^{-1}\) for each \(x\in Q\), the core operation restricts to \(x*y=yxy\) on \(Q\) \cite[Proposition~6.2]{Bergman}. For each \(x,y\in Q\), the trajectory starting at \(x,y\) has \(i\)-th term \(x(xy)^i\). Hence \(Q\) satisfies \(B_n\) if and only if \((xy)^n=1\) for all \(x,y\in Q\).

\section{Odd exponents}

\begin{proposition}\label{prop:odd}
For every odd prime power \(m=p^a\geq3\), there is a finite kei satisfying \(B_m\) with a displacement of order \(pm\).
\end{proposition}

Let \(A_0\) be the nonunital associative algebra over \(\mathbb F_p\) with basis the nonempty words of length at most \(m+2\) in \(X,Y,Z,W\). The product of two basis words is their concatenation if its length is at most \(m+2\), and is zero otherwise. The degree of a word is its length.

Let \(J\) be the two-sided ideal generated by \(u^m\) for all \(u\) in the odd-degree part of \(A_0\), and put \(A=A_0/J\). For each \(u\in A_0\), let \(u_j\) denote its degree-\(j\) part. Assume that \(u\) belongs to the odd-degree part. Then in \(A_0\) we have
\begin{equation}\label{eq:power}
u^m=u_1^m+\sum_{i=0}^{m-1}u_1^i u_3 u_1^{m-1-i}.
\end{equation}
Each term of degree at most \(m+2\) has either \(m\) factors of degree one or \(m-1\) factors of degree one and one factor of degree three. Since \(u_1^m\) is itself a defining relation, \(J\) is homogeneous. Its generators have degrees \(m\) and \(m+2\).

\begin{lemma}\label{lem:functional}
Let \(P=\sum_{i=0}^{m-1}X^i(YZ-ZY)X^{m-1-i}\). Then \(PW-WP\) is nonzero in \(A\).
\end{lemma}

\begin{proof}
Let \(f\) be the linear functional on \(A_0\) defined by the tables below and zero on the other basis words. Each word in the tables has \(m-1\) occurrences of \(X\) and one occurrence of each of \(Y,Z,W\). If \(m\geq5\), the values are
\[
\begin{array}{c|r}
\text{Word}& f\\ \hline
ZYX^{m-1}W&1\\
ZYX^{m-2}WX&-1\\
ZXYX^{m-2}W&-1\\
ZXYX^{m-3}WX&1
\end{array}
\]
The four words are obtained from the first word by independently swapping positions \(2,3\) and positions \(m+1,m+2\). Each swap reverses the sign. Fix a prefix and a suffix of total length two. The sum of the values of \(f\) over words with this prefix and suffix is zero. Indeed, the positions in the prefix and suffix meet at most one of the two pairs of swapped positions. Swapping the other pair preserves the prefix and suffix and reverses the sign. Likewise, any three consecutive positions meet at most one of the two pairs when \(m\geq5\). It follows that the signed count of occurrences of each consecutive three-letter block is zero.

If \(m=3\), use the following table. For each choice of prefix and suffix lengths with sum two, group the words by their prefixes and suffixes. The values of \(f\) cancel in pairs in each group. The signed count of occurrences of each consecutive three-letter block is also zero.
\begin{equation}\label{eq:three-certificate}
\begin{array}{c|r@{\qquad}c|r}
ZXXWY&1&ZXWXY&-1\\
YZXXW&-1&YZXWX&1\\
YXZXW&1&YXZWX&-1\\
XZXWY&-1&XZWXY&1
\end{array}
\end{equation}

We show that \(f(J)=0\). Since \(f\) vanishes outside degree \(m+2\), it suffices to consider that degree. In a product \(l u_1^m r\) of degree \(m+2\), the words \(l,r\) specify a prefix and a suffix of total length two. The coefficients of the words with the prescribed multidegree and these boundaries are equal. Hence the first cancellation gives \(f(l u_1^m r)=0\). Next, expand \(u_3\) in words in the degree-\((m+2)\) part of \eqref{eq:power}. For each fixed word of degree three, the multidegree of the remaining linear factors is fixed. Therefore the scalar coefficient is the same at every occurrence of that word as a consecutive block. The second cancellation gives zero for this contribution.

Assume that \(m\geq5\). Among the words in the first table, only \(ZYX^{m-1}W\) occurs in \(PW-WP\), with coefficient \(-1\). The second table also gives \(f(PW-WP)=-1\) when \(m=3\). Since \(f(J)=0\), it follows that \(PW-WP\) is nonzero in \(A\).
\end{proof}

\begin{proof}[Proof of Proposition \ref{prop:odd}]
Let \(\sigma\) be the grading involution of \(A\) that acts by \((-1)^j\) on the degree-\(j\) part. It induces an automorphism of the algebra group \(G=1+A\) \cite{Halasi}. Multiplication is taken in the unital extension of \(A\). Since \(A\) is nilpotent, the inverse of \(1+a\) for \(a\in A\) is given by a finite geometric series. In particular, \(|G|=p^{\dim_{\mathbb F_p}A}\).

Let \(H=G\rtimes\langle s\rangle\), where \(s^2=1\) and \(sgs^{-1}=\sigma(g)\). Let \(Q\) be the set of involutions in \(Gs\). This set is invariant under conjugation in \(H\) because \(Gs\) is a coset of a normal subgroup of index two. Every element of \(Q\) is conjugate to \(s\). Indeed, assume that \(v\in G\) and \(vs\in Q\). Then \(\sigma(v)=v^{-1}\). Since \(v\) has odd order, choose \(k\) with \(2k\equiv1\) modulo that order. Then \(v^k s v^{-k}=v^{2k}s=vs\).

Assume that \(v\in G\) and \(svs^{-1}=v^{-1}\). Since \(2\) is invertible and \(v-1\) is nilpotent, \(v+1\) is invertible. Let \(b=(v-1)(v+1)^{-1}\in A\). Then \(\sigma(b)=-b\), and the Cayley transform gives
\[
v=C(b)=(1+b)(1-b)^{-1}.
\]
By construction, \(b^m=0\) for each \(b\) in the odd-degree part of \(A\). Since \(m\) is a power of \(p\), the binomial identity in the commutative subalgebra generated by \(b\) gives \((1+b)^m=(1-b)^m=1\). Thus \(C(b)^m=1\). Let \(x,y\in Q\). Then \(xy\in G\) and \(x(xy)x^{-1}=(xy)^{-1}\). Since \(x\) is conjugate to \(s\), the preceding argument gives \((xy)^m=1\). Thus \(Q\) satisfies \(B_m\).

For each \(V\in\{X,Y,Z,W\}\), the element \(C(V)s\) is an involution in \(Gs\). Therefore \(C(V)\) is a product of two elements of \(Q\). For \(a,b\in G\), let \([a,b]=aba^{-1}b^{-1}\), and put \(g=C(X)[C(Y),C(Z)]\). Conjugation by \(g\) on \(Q\) is a displacement \(T\). The degree-one part of \(g-1\) is \(2X\), and its degree-two part is \(2X^2+4(YZ-ZY)\). Because \(g^m-1=(g-1)^m\), its degree-\(m\) part is zero, and its degree-\((m+1)\) part is \(2^{m+1}P\). The contribution using \(2X^2\) is \(m2^mX^{m+1}=0\) in characteristic \(p\).

Write \(g^m-1=2^{m+1}P+U\), where \(U\) has degree \(m+2\). The degree-\((m+2)\) part of \(g^mC(W)-C(W)g^m\) is \(2^{m+2}(PW-WP)\). By Lemma~\ref{lem:functional} it is nonzero. Since \(C(W)\) is a product of two elements of \(Q\) and \(g^m\) does not commute with \(C(W)\), we have \(T^m\ne\mathrm{id}\). Also, \((g^m-1)^2=0\) by the degree bound in \(A\), and hence \(g^{mp}=1\). Since \(m\) is a power of \(p\), the order of \(T\) is \(mp\).
\end{proof}

Assume that \(n\geq3\) is odd. Let \(p\) be a prime divisor of \(n\), and let \(m=p^{v_p(n)}\) be the largest power of \(p\) dividing \(n\). Let \(Q\) be the kei constructed in Proposition~\ref{prop:odd}. For each \(x,y\in Q\), the order of \(xy\) divides \(m\). It follows that \(B_n\) holds. The order \(mp\) of \(T\) does not divide \(n\), so \(T^n\ne\mathrm{id}\).

\section{Even exponents}

Let \(n\geq4\) be even. If \(4\mid n\), set \(p=2\). If \(n\equiv2\pmod4\), choose an odd prime \(p\mid n\). In both cases let \(m=p^{v_p(n)}\). If \(p=2\), let \(G\) be the group of upper triangular matrices of size \(m+2\) over \(\mathbb F_2\) with all diagonal entries equal to \(1\). If \(p\) is odd, let \(G\) be the group of upper triangular matrices of size \(m+1\) over \(\mathbb F_p\) with diagonal entries in \(\{1,-1\}\). Let \(Q\) be the set of involutions \(x\in G\) satisfying \(\operatorname{rank}(x-I)=1\), where \(I\) is the identity matrix. Since rank is invariant under conjugation, \(Q\) is invariant under conjugation in \(G\).

Let \(x,y\in Q\). Since \(xy-I=(x-I)y+(y-I)\), the matrix \(xy-I\) has rank at most two. In characteristic two it is nilpotent. A nilpotent matrix of rank at most two has cube zero because its restriction to its image is nilpotent on a space of dimension at most two. Thus \((xy)^4=I\). In odd characteristic, \((xy)^2-I=(xy-I)(xy+I)\) is strictly upper triangular and has rank at most two. Its cube is zero, so \((xy)^{2p}=I\). In the first case \(4\mid n\), and in the second \(2p\mid n\). Hence \(Q\) satisfies \(B_n\) in both cases.

Let \(d\) be the size of the matrices in \(G\), and let \(E_{ij}\) denote the matrix unit in position \((i,j)\). For each \(1\leq i<d\), put \(T_i=I+E_{i,i+1}\). In characteristic two each \(T_i\) belongs to \(Q\) and \(m\) is even. In odd characteristic let \(D_i=I-2E_{ii}\). Since \(D_iT_iD_i=T_i^{-1}\), the matrix \(D_iT_i\) is an involution. Moreover, \(D_iT_i-I=-2E_{ii}-E_{i,i+1}\) has rank one. Thus \(T_i=D_i(D_iT_i)\) is a product of two members of \(Q\). Put \(g=T_m\cdots T_1\). In both cases conjugation by \(g\) induces a displacement on \(Q\). We have
\[
g=I+\sum_{i=1}^{m} E_{i,i+1},
\qquad
g^n=I+(n/m)E_{1,m+1}.
\]
The first equality uses the decreasing order of the factors. The second follows by taking the \(m\)-th power in characteristic \(p\) and then using \(E_{1,m+1}^2=0\). The coefficient \(n/m\) is nonzero in \(\mathbb F_p\). In characteristic two, the matrix \(g^n\) does not commute with \(T_{m+1}\in Q\) because \(E_{1,m+1}E_{m+1,m+2}=E_{1,m+2}\), and \(E_{m+1,m+2}E_{1,m+1}=0\). In odd characteristic, conjugation by \(D_1\in Q\) changes the sign of the nonzero entry in position \((1,m+1)\). In both cases the \(n\)-th power of the displacement moves an element of \(Q\).

If \(n=1\), then \(B_1\) implies that the kei has one element. For \(n=2\), \(B_2\) is the identity \(x*y=x\). The core operation on an elementary abelian \(2\)-group is \(x*y=x\), so any trivial kei embeds in the core of a sufficiently large such group \cite[Lemma~4.1]{Bergman}. This finishes the proof of Theorem~\ref{thm:main}.

\section*{Use of generative AI}

Under the authors' direction and supervision, OpenAI's ChatGPT was used
in parts of the development and verification of the arguments and in the
preparation of this manuscript. The authors take responsibility for the
contents of the manuscript.

\end{document}